\documentclass[11pt]{amsart}
\usepackage[T1]{fontenc}
\usepackage{lmodern,microtype}
\usepackage[margin=1.05in]{geometry}
\usepackage{amsmath,amssymb,amsthm,mathtools}
\usepackage[colorlinks=true,linkcolor=blue,citecolor=blue,urlcolor=blue,
 hypertexnames=false,
 pdftitle={A midpoint identity and a converse for alternating double t-values},
 pdfauthor={Cezar Lupu}]{hyperref}

\newtheorem{theorem}{Theorem}[section]
\newtheorem{proposition}[theorem]{Proposition}
\newtheorem{corollary}[theorem]{Corollary}
\newtheorem{lemma}[theorem]{Lemma}
\theoremstyle{definition}
\newtheorem{remark}[theorem]{Remark}
\numberwithin{equation}{section}

\newcommand{\Q}{\mathbb{Q}}
\newcommand{\Odd}{\mathcal{O}}
\newcommand{\Tw}{\mathcal{T}_w}
\newcommand{\Pw}{\mathcal{P}_w}
\newcommand{\spn}{\operatorname{span}_{\Q}}
\newcommand{\Lop}{\mathcal{L}}
\newcommand{\AN}{\mathcal{A}_N}
\newcommand{\D}[2]{D_{#1,#2}}
\DeclareMathOperator{\Li}{Li}
\allowdisplaybreaks[1]

\begin{document}

\title[A midpoint identity for double $t$-values]{A midpoint identity and a converse\\
for alternating double $t$-values}

\author{Cezar Lupu}
\address{Beijing Institute of Mathematical Sciences and Applications (BIMSA), Beijing, P. R. China}
\address{Yau Mathematical Sciences Center (YMSC), Tsinghua University, Beijing, P. R. China}

\date{December 28, 2026}


\begin{abstract}
In this paper, we give an explicit binomial formula which expresses every
doubly barred double $t$-value with odd arguments in terms of ordinary
$t$-values of the same weight and depth at most two. This answers a question
of Charlton. Moreover, we show that for arguments at least two the reduction
can be reversed modulo products. More precisely, in each even weight we
construct an invertible rational matrix between the two families of double
values with odd arguments, where one ordering of each pair is taken. The proof
relies on an operator acting on antisymmetric polynomials, for which we compute
the $2$-adic valuation of the determinant. The even rows of the same identity
provide an elementary proof of a spanning result of Jin and Li. Finally, we
apply our formula to a Dirichlet series which arises from a Putnam problem on
odd divisors.
\end{abstract}

\maketitle

\section{Introduction and statement of results}\label{intro}

For positive integers $s_1,\ldots,s_r$ with $s_1\ge2$, the \emph{multiple zeta
values} are defined by the convergent series
\[
 \zeta(s_1,\ldots,s_r)
   =\sum_{n_1>n_2>\cdots>n_r\ge1}\frac{1}{n_1^{s_1}n_2^{s_2}\cdots n_r^{s_r}}.
\]
The integer $r$ is called the \emph{depth} and $s_1+\cdots+s_r$ is called the
\emph{weight}. The case of depth two goes back to Euler, while the systematic
study of these numbers was initiated in the early 1990s by Hoffman \cite{H1}
and Zagier \cite{Zag1}. One of the main results of the subject is Brown's
theorem \cite{Br}, conjectured by Hoffman, which asserts that every multiple
zeta value is a $\Q$-linear combination of the values $\zeta(s_1,\ldots,s_r)$
with $s_i\in\{2,3\}$. Brown's proof makes essential use of Zagier's evaluation
\cite{Zag2} of $\zeta(2,\ldots,2,3,2,\ldots,2)$.

In \cite{H}, Hoffman introduced an odd variant of the multiple zeta values, the
so-called \emph{multiple $t$-values}, in which the summation is restricted to
odd integers. The analogue of Brown's theorem in this setting is due to
Murakami \cite{M}. Elementary proofs of Zagier's formula and of its odd
variant can be found in \cite{LLO}; see also \cite{Lu}. In what follows, we are concerned with
the double $t$-values and with their alternating versions.

Let $\Odd=\{1,3,5,\ldots\}$ be the set of positive odd integers and let
$\chi(a)=(-1)^{(a-1)/2}$ for $a\in\Odd$. We write
\begin{equation}\label{notation}
 t(p,q)=\sum_{\substack{a>b\\a,b\in\Odd}}\frac{1}{a^pb^q},
 \qquad
 \D pq=t(\overline{p},\overline{q})
      =\sum_{\substack{a>b\\a,b\in\Odd}}\frac{\chi(a)\chi(b)}{a^pb^q}.
\end{equation}
Both series converge absolutely for all integers $p\ge2$ and $q\ge1$. For $p=1$
we shall only use the alternating sum $\D1q$, which is understood as the limit
of the sums with a cutoff on $a$. The corresponding single values are
\[
 t(r)=\sum_{a\in\Odd}\frac{1}{a^r}=(1-2^{-r})\zeta(r)\quad(r>1),
 \qquad
 \beta(r)=\sum_{a\in\Odd}\frac{\chi(a)}{a^r}\quad(r\ge1),
\]
where $\beta$ is the Dirichlet beta function.

If we split the product $\beta(p)\beta(q)$ according to $a>b$, $a<b$ and $a=b$,
we obtain
\begin{equation}\label{beta}
 \D pq+\D qp=\beta(p)\beta(q)-t(p+q).
\end{equation}
When $p$ and $q$ are both odd, the right-hand side is a rational multiple of
$t(p+q)$, by Euler's classical evaluations. Therefore, \eqref{beta} determines
the diagonal values $\D pp$ and the sum of the two orders of each pair, but it
gives no information about the individual values. The first pair of distinct odd
arguments greater than one occurs in weight eight, namely $\D35$ and $\D53$.

In his study of multiple $S$- and $T$-values, Charlton
\cite[Proposition~24]{Ch} evaluated $\D1{2\ell+1}$ by means of generalized
doubling. He also asked whether a similar method applies to two arbitrary odd
arguments, where the target is given either by alternating double zeta values or
by ordinary multiple $t$-values \cite[Remark~25 and p.~1059]{Ch}. We remark that
his convention for a single bar differs from $\chi$ by a minus sign, and this
sign cancels in \eqref{notation}.

Our starting point is the following simple observation. Given two odd integers
$a>b>0$, exactly one of the two numbers $\frac{a+b}{2}$ and $\frac{a-b}{2}$
is odd. If we denote this odd number by $c$, then $2c-a=\chi(a)\chi(b)\,b$.
In other words, for fixed $c$ the signed summand becomes a rational function of
$a$ whose only poles are at $0$ and $2c$, and the parity of the exponent of the
second pole decides which of the two sums in \eqref{notation} is recovered. This
leads to our first main result.

\begin{theorem}[Midpoint identity]\label{thmid}
Let $p\ge2$ and $q\ge1$ be integers and let $w=p+q$. Put
\[
 A_j=\binom{w-j-1}{q-1},\qquad B_j=\binom{w-j-1}{p-1},\qquad
 M_{p,q}=
 \begin{cases}
   \D pq, & q\text{ odd},\\
   t(p,q), & q\text{ even}.
 \end{cases}
\]
Then, we have
\begin{equation}\label{mid}
\begin{aligned}
 M_{p,q}={}&-\frac{A_1}{2^{w-1}}\,t(w)
   +\sum_{j=2}^{p}\frac{A_j}{2^{w-j}}\,t(j,w-j)\\
 &+\sum_{j=2}^{q}\frac{B_j}{2^{w-j}}
   \Bigl(t(w-j,j)+(-1)^j\,t(j)\,t(w-j)\Bigr).
\end{aligned}
\end{equation}
\end{theorem}

In particular, for odd $q$ the formula \eqref{mid} removes both bars at once and
the depth does not increase. This answers the question of Charlton; see
Corollary \ref{charlton} for the precise statement, which also covers the case
$p=1$.

It is natural to ask how much information is lost in this reduction. Our second
main result shows that, modulo products, the reduction can be reversed. For a fixed even
integer $w\ge4$, let us define
\begin{align*}
 \Tw&=\spn\{t(j,w-j):2\le j\le w-2\},\\
 \Pw&=\Q\,t(w)+\spn\{t(j)t(w-j):2\le j\le w-2\},\\
 I_w&=\{p:3\le p<w/2,\ p\text{ odd}\}.
\end{align*}
By Euler's theorem, the space $\Pw$ is generated by $\zeta(w)$ and by the
products $\zeta(j)\zeta(w-j)$ with $j$ odd and $3\le j\le w/2$. Moreover, we
shall see in Section \ref{secforward} that $\Pw\subseteq\Tw$. We use brackets to
denote classes modulo $\Pw$, and the elements of $I_w$ are listed in increasing
order.

\begin{theorem}[Converse]\label{thconv}
For every even integer $w\ge4$, we have
\begin{equation}\label{mainspan}
 \Tw=\Pw+\spn\{\D p{w-p}:p\in I_w\}.
\end{equation}
More precisely, there exists an explicitly computable invertible rational matrix
$H_w$ of size $\lfloor(w-4)/4\rfloor$ such that
\begin{equation}\label{mainmatrix}
 \bigl([\D p{w-p}]\bigr)_{p\in I_w}=H_w\,\bigl([t(p,w-p)]\bigr)_{p\in I_w},
\end{equation}
where both families are regarded as column vectors.
\end{theorem}

For example, $H_8=(-9/208)$, and the first two-by-two matrix appears in weight
twelve; see Section \ref{examples}. We would like to emphasize that the
invertibility of $H_w$ is a statement about the rational change of generators.
It does not exclude the existence of rational relations among the entries of
either family.

\subsection*{Relation to earlier work}
The method of generalized doubling goes back to Bl\"umlein, Broadhurst and
Vermaseren \cite[\S4]{BBV}; see also Zhao \cite[\S14.2.5]{Z} and the functional
version of Charlton \cite[Lemma~23]{Ch}. In Section \ref{secforward} we give a
direct proof of \eqref{mid}, in which the two complementary sets of odd lattice
points are treated simultaneously.

Xu and Zhao \cite[Theorem~4.1]{XZ} proved that a certain family of motivic
alternating values, which includes $\D pq$ with $p\ge2$ and odd $q\ge3$, is
unramified. They use increasing indices and a factor $2^d$ in depth $d$, so that
$t_{\rm XZ}(\bar q,\bar p)=4\D pq$ in our notation. By taking periods and using
Murakami's theorem \cite{M}, it follows that these values are $\Q$-linear
combinations of ordinary multiple $t$-values with all entries in $\{2,3\}$.
However, in this argument the depth is allowed to grow. On the other hand,
formula \eqref{mid} has explicit coefficients, stays in depth at most two and,
for $p,q\ge2$, involves only indices which are at least two.

In the opposite direction, Kaneko and Tasaka \cite[\S3.2, Remark~2]{KT}
conjectured a spanning result for the ordinary double $t$-values of even weight,
and this was proved by Jin and Li \cite[Theorem~4.11]{JL} using motivic methods.
We recover their spanning statement from the even rows of \eqref{mid} by means of
an elementary estimate for row sums. The proof of Theorem \ref{thconv} is more
delicate, since it uses the rows of both parities together with a $2$-adic
computation of a determinant.

\subsection*{Organization of the paper}
This paper is organized as follows. In Section \ref{secforward} we prove Theorem
\ref{thmid} and we deduce the reduction to depth two. In Section \ref{matrix} we
rewrite the identity in even weight as a linear system and we give an elementary
proof of the spanning result of Jin and Li. Section \ref{converse} is devoted to
the proof of Theorem \ref{thconv}. In Section \ref{examples} we work out the
weights eight and twelve. In Section \ref{putnam} we apply the midpoint identity
to a Dirichlet series related to Problem B6 of the 2015 Putnam Competition. We
end the paper with some comments and remarks in Section \ref{comments}.


\section{Proof of the midpoint identity}\label{secforward}

\subsection{A permutation of the odd integers}
Let $a,b\in\Odd$ with $a>b$. If $a\equiv b\pmod 4$, then $(a+b)/2$ is odd, and
otherwise $(a-b)/2$ is odd. Hence, for fixed $a$, we may consider the map
\[
 b\longmapsto c=\frac{a+\chi(a)\chi(b)\,b}{2}.
\]
We claim that this map permutes the positive odd integers smaller than $a$.
Indeed, given an odd integer $c$ with $0<c<a$, the integer $b=|2c-a|$ is
positive, odd and smaller than $a$. The two possible midpoints associated with
this $b$ are $c$ and $a-c$, and only $c$ is odd.

In order to see the connection with generalized doubling, let us put
\[
 P=\frac{t(p,q)+\D pq}{2},\qquad Q=\frac{t(p,q)-\D pq}{2}.
\]
Thus $P$ collects the pairs with $a\equiv b\pmod4$ and $Q$ collects the remaining
ones. The substitution $a+b=2c$ in $P$, which is the one used in generalized
doubling, and the substitution $a-b=2c$ in $Q$ give
\[
 P=\sum_{\substack{a,c\in\Odd\\ c<a<2c}}\frac{1}{a^p(2c-a)^q},
 \qquad
 Q=\sum_{\substack{a,c\in\Odd\\ a>2c}}\frac{1}{a^p(a-2c)^q}.
\]
Since $2c$ is even, there is no odd $a$ on the line $a=2c$. Now, we have
$P+(-1)^qQ=\D pq$ for odd $q$ and $P+(-1)^qQ=t(p,q)$ for even $q$. Therefore,
in both cases, we obtain
\begin{equation}\label{region}
 M_{p,q}=\sum_{\substack{a>c\\a,c\in\Odd}}\frac{1}{a^p(2c-a)^q}.
\end{equation}
The permutation above preserves any cutoff on $a$. Moreover, the series
\eqref{region} converges absolutely, because the sum of the absolute values of
its terms is at most $\sum_{a\ge1}a^{-p}(1+\log a)$.

\subsection{The contribution of the simple poles}
Before we proceed to the proof of Theorem \ref{thmid}, we need a lemma which
takes care of the only convergence issue. For $c\in\Odd$ let us define
\[
 K_c(a)=\frac1a+\frac1{2c-a},
 \qquad
 h_c=\sum_{\substack{r\in\Odd\\r<2c}}\frac1r.
\]

\begin{lemma}\label{poles}
For every $c\in\Odd$, we have
\[
 \sum_{\substack{a\in\Odd\\a>c}}K_c(a)=-\frac1c
 \qquad\text{and}\qquad
 \sum_{\substack{a\in\Odd\\a>c}}|K_c(a)|=2h_c-\frac1c.
\]
\end{lemma}

\begin{proof}
We split the sum at $2c$. When $c<a<2c$, the denominators $a$ and $2c-a$ taken
together run exactly once through all positive odd integers below $2c$, except
for $c$ itself. Hence the terms are positive and their sum equals $h_c-1/c$.

When $a>2c$, the terms are negative. For an odd cutoff $R>2c$, a shift by $2c$
in the second fraction gives
\[
 \sum_{\substack{a\in\Odd\\2c<a\le R}}\left(\frac1a-\frac1{a-2c}\right)
 =-h_c+\sum_{\substack{r\in\Odd\\R-2c<r\le R}}\frac1r.
\]
For fixed $c$ the last sum has $c$ terms and tends to zero as $R\to\infty$, so
that this part contributes $-h_c$. By adding, respectively subtracting, the two
contributions, the lemma follows immediately.
\end{proof}

\subsection{Proof of Theorem \texorpdfstring{\ref{thmid}}{1.1}}
We expand the summand of \eqref{region} into partial fractions with respect to
$a$, namely
\begin{equation}\label{pf}
 \frac{1}{a^p(2c-a)^q}
 =\sum_{j=1}^{p}\frac{A_j}{(2c)^{w-j}a^j}
 +\sum_{j=1}^{q}\frac{B_j}{(2c)^{w-j}(2c-a)^j}.
\end{equation}
Indeed, the coefficient of $a^{-j}$ is obtained from the term of degree $p-j$ in
the expansion of $(1-a/(2c))^{-q}$, and the coefficients at the other pole follow
by symmetry. The difference of the two sides of \eqref{pf} is a polynomial in $a$
which tends to zero at infinity, so it vanishes identically.

Let us sum \eqref{pf} over $a>c$ and then over $c$. Since
$A_1=B_1=\binom{w-2}{p-1}$, the two simple poles appear together as
$A_1(2c)^{1-w}K_c(a)$. By Lemma \ref{poles}, the sum of the absolute values of
these terms is bounded by a constant times $\sum_{c\ge1}c^{1-w}\log(2c)$, which
is finite since $w\ge3$, and their total contribution is
\[
 -\frac{A_1}{2^{w-1}}\sum_{c\in\Odd}\frac{1}{c^{w}}=-\frac{A_1}{2^{w-1}}\,t(w).
\]

For $j\ge2$ the terms with $a^{-j}$ give $2^{j-w}A_j\,t(j,w-j)$, and this
includes the case $w-j=1$. For the terms with $(2c-a)^{-j}$ we split again at
$2c$ and we get
\[
 \sum_{\substack{a\in\Odd\\a>c}}\frac{1}{(2c-a)^j}
 =\sum_{\substack{b\in\Odd\\b<c}}\frac{1}{b^j}+(-1)^j\,t(j).
\]
The corresponding sum of absolute values is at most $2t(j)$, and
$w-j\ge p\ge2$. Hence we may multiply by $2^{j-w}B_jc^{j-w}$ and sum over $c$ to
obtain
\[
 \frac{B_j}{2^{w-j}}\Bigl(t(w-j,j)+(-1)^j\,t(j)\,t(w-j)\Bigr).
\]
Putting all these contributions together, we arrive at \eqref{mid}, which is
exactly what we wanted to prove. \qed

\subsection{Reduction to depth two}
Let us recall the stuffle relation for ordinary $t$-values,
\begin{equation}\label{stuffle}
 t(r)t(s)=t(r,s)+t(s,r)+t(r+s)\qquad(r,s\ge2).
\end{equation}
For even $w\ge4$ we apply it with $r=2$ and $s=w-2$, and we obtain
\begin{equation}\label{single}
 t(2,w-2)+t(w-2,2)=\left(\frac{t(2)t(w-2)}{t(w)}-1\right)t(w).
\end{equation}
By Euler's evaluation of the even zeta values, the coefficient of $t(w)$ on the
right-hand side is rational. It is also strictly positive, since the left-hand
side is positive. This shows that $t(w)\in\Tw$ and therefore, by \eqref{stuffle},
$\Pw\subseteq\Tw$.

\begin{corollary}\label{charlton}
Let $p,q$ be positive odd integers of weight $w=p+q\ge4$. Then
\[
 \D pq\in\spn\{t(j,w-j):2\le j\le w-1\}.
\]
Moreover, if $p,q\ge3$, then $\D pq\in\Tw$.
\end{corollary}

\begin{proof}
Assume first that $p\ge3$. In this case, the assertion follows from \eqref{mid},
where $t(w)$ and the products $t(j)t(w-j)$ are rewritten by means of
\eqref{single} and \eqref{stuffle}. In particular, for $q=1$ we get
\begin{equation}\label{unit}
 \D p1=-\frac{t(p+1)}{2^p}+\sum_{j=2}^{p}\frac{t(j,p+1-j)}{2^{p+1-j}}.
\end{equation}

Now, let $p=1$, so that $q\ge3$. We cut both beta series off at the same odd
integer. The diagonal part tends to $t(q+1)$, and the triangle which defines
$\D q1$ converges absolutely. Therefore, the other triangle converges as well,
and its limit $\D1q$ satisfies \eqref{beta}. Since $q$ is odd, the product
$\beta(1)\beta(q)$ is a rational multiple of $t(q+1)$, by Euler's evaluations of
the beta function at odd integers. Hence $\D1q+\D q1\in\Q\,t(q+1)$, and we are
done by the first case.
\end{proof}

\begin{remark}\label{remalt}
The same cutoff argument gives $2\D11=\beta(1)^2-t(2)$, that is,
$\D11=-\pi^2/32$. In order to obtain the formulation in terms of alternating
double zeta values, let us put
\[
 E_{\epsilon,\delta}(r,s)=\sum_{a>b\ge1}\frac{\epsilon^a\delta^b}{a^rb^s},
 \qquad \epsilon,\delta\in\{\pm1\}.
\]
Then, for $r\ge2$ and $s\ge1$, by selecting the odd indices we have
\[
 4t(r,s)=E_{+,+}(r,s)-E_{-,+}(r,s)-E_{+,-}(r,s)+E_{-,-}(r,s).
\]
Moreover, the unbarred term $E_{+,+}$ can be eliminated using the distribution
relation
\[
 \sum_{\epsilon,\delta=\pm1}E_{\epsilon,\delta}(r,s)=2^{2-r-s}E_{+,+}(r,s).
\]
\end{remark}

\section{Ordinary double \texorpdfstring{$t$}{t}-values of even weight}\label{matrix}

Throughout this section, $w\ge4$ is a fixed even integer. For $2\le j\le w-2$ we
write $v_j=[t(j,w-j)]$ for the class modulo $\Pw$. By \eqref{stuffle}, we have
$v_{w-j}=-v_j$ and, in particular, $v_{w/2}=0$. Similarly, for odd $p$ with
$3\le p\le w-3$, we write $d_p=[\D p{w-p}]$. These classes belong to $\Tw/\Pw$ by
Corollary \ref{charlton}, and \eqref{beta} gives $d_{w-p}=-d_p$.

For $2\le p,j\le w-2$ let us define
\begin{equation}\label{kdef}
 K_{pj}=\frac{1}{2^{w-j}}
 \left\{\binom{w-j-1}{w-p-1}-\binom{w-j-1}{p-1}\right\},
\end{equation}
where the binomial coefficients outside the usual range are equal to zero. We
apply Theorem \ref{thmid} with $q=w-p$, which has the same parity as $p$. The
terms with $t(w)$ and with products vanish in the quotient, while
$[t(w-j,j)]=-v_j$. Therefore, the two parities in \eqref{mid} combine into the
single linear system
\begin{equation}\label{rows}
 \sum_{j=2}^{w-2}K_{pj}v_j=
 \begin{cases}
   v_p, & p\text{ even},\\
   d_p, & p\text{ odd}.
 \end{cases}
\end{equation}
Let us also note that $K_{w-p,j}=-K_{pj}$.

\subsection{An estimate for the row sums}
If we take $q=w-p$ and we substitute $a=c=1$ in the partial fraction expansion
\eqref{pf}, we obtain
\[
 \sum_{j=1}^{w-2}2^{j-w}(A_j+B_j)=1.
\]
The term with $j=1$ equals $2^{2-w}\binom{w-2}{p-1}$, and consequently
\begin{equation}\label{bound}
 \sum_{j=2}^{w-2}|K_{pj}|\le1-2^{2-w}\binom{w-2}{p-1}<1.
\end{equation}
We point out that \eqref{pf} is used here only at one point, so no summation over
odd integers is involved.

Next, we keep one element of each pair $\{j,w-j\}$. Let
$J=\{2,\ldots,w/2-1\}$ and write $J=E\cup O$, where $E$ and $O$ are the subsets
of even and odd elements, respectively. Thus $O=I_w$. Since $v_{w-j}=-v_j$, we
are led to the matrix
\begin{equation}\label{fold}
 R_{pj}=K_{pj}-K_{p,w-j},\qquad p,j\in J.
\end{equation}
We use the subscripts $E$ and $O$ for the blocks of $R$ and for the corresponding
parts of the column vectors $v$ and $d$. Then, the equations \eqref{rows} with
$p\in J$ become
\begin{equation}\label{blocks}
\begin{aligned}
 (I-R_{EE})v_E&=R_{EO}v_O,\\
 d_O&=R_{OE}v_E+R_{OO}v_O.
\end{aligned}
\end{equation}
By \eqref{bound} and the triangle inequality, in each row of $R$ the sum of the
absolute values of the entries is less than one. Hence $I-R_{EE}$ is strictly
diagonally dominant and, in particular, it is invertible over $\Q$. Empty blocks
are allowed throughout, and the determinant of a matrix of order zero is equal
to one.

\begin{proposition}\label{ordinary}
For every even integer $w\ge4$, we have
\begin{equation}\label{ordinaryspan}
 \Tw=\Q\,t(w)+\spn\{t(j,w-j):3\le j\le w-3,\ j\text{ odd}\}.
\end{equation}
Moreover, the relation \eqref{mainmatrix} holds with the rational matrix
\begin{equation}\label{schur}
 H_w=R_{OO}+R_{OE}(I-R_{EE})^{-1}R_{EO}.
\end{equation}
\end{proposition}

\begin{proof}
From the first equation of \eqref{blocks} we get
$v_E=(I-R_{EE})^{-1}R_{EO}v_O$, so every even component of $v$ is a rational
linear combination of the odd ones. It remains to lift this statement from the
quotient $\Tw/\Pw$ to $\Tw$. A product of two even single values lies in
$\Q\,t(w)$, by Euler's theorem. For the products of two odd single values, we use
\eqref{stuffle} to write them in terms of $t(w)$ and of double values with odd
arguments. This proves \eqref{ordinaryspan}. Finally, if we substitute the
formula for $v_E$ into the second equation of \eqref{blocks}, we obtain
\eqref{schur}.
\end{proof}

\begin{remark}\label{remJL}
If we adjoin $t(w-1,1)$ to both sides of \eqref{ordinaryspan}, we recover the
spanning result of Jin and Li \cite[Theorem~4.11]{JL}, written in our order of
the indices. However, the estimate \eqref{bound} alone does not imply that $H_w$
is invertible. For this purpose, we need to consider all the equations
simultaneously.
\end{remark}

\section{Proof of the converse}\label{converse}

Let us write $N=w-2=2m$, and let $\AN$ be the space of homogeneous polynomials
$f\in\Q[x,y]$ of degree $N$ which satisfy $f(y,x)=-f(x,y)$. We define
\begin{equation}\label{op}
 (\Lop f)(x,y)=f(x,z)-f(y,z)-f(x,y)+f(-x,y),\qquad z=\frac{x+y}{2}.
\end{equation}
Since $N$ is even, we have $f(-y,x)=f(y,-x)=-f(-x,y)$, and thus $\Lop$ maps $\AN$
to itself. Also, a direct computation shows that $\Lop$ fixes the polynomial
$x^N-y^N$. Therefore, $\Lop$ induces an operator on the quotient
$\AN/\langle x^N-y^N\rangle_{\Q}$. As we shall see below, the matrix of this
induced operator contains precisely the blocks from \eqref{blocks}. The key
ingredient is the following lemma, in which $\nu_2$ denotes the $2$-adic
valuation, normalized by $\nu_2(2)=1$.

\begin{lemma}\label{det}
For every $m\ge1$, the operator $\Lop$ on $\mathcal A_{2m}$ is invertible and
\begin{equation}\label{val}
 \nu_2(\det\Lop)=-m(m-1).
\end{equation}
\end{lemma}

\begin{proof}
We change the variables to $x=u+v$, $y=u-v$ and we put $G(u,v)=f(u+v,u-v)$.
Swapping $x$ and $y$ changes $v$ into $-v$, so $G$ is odd in $v$. Since $G$ is
homogeneous of even degree, it is also odd in $u$. Conversely, these two
conditions characterize the transformed space. Therefore, we may write
\[
 G(u,v)=\sum_{\substack{1\le s<N\\s\text{ odd}}}c_s\,u^{N-s}v^s.
\]

In the new variables we have $z=u$. Using $-f(y,z)=f(z,y)$ and the fact that $G$
has even degree, we see that the transformed operator sends $G$ to
\begin{equation}\label{transformed}
 G\left(u+\frac v2,\frac v2\right)+G\left(u-\frac v2,\frac v2\right)
 -G(u,v)+G(v,u).
\end{equation}
Let $r$ be odd with $1\le r\le N-1$. In the expansion of
$(u\pm v/2)^{N-s}(v/2)^s$, the monomial $u^{N-r}v^r$ is obtained by choosing the
power $r-s$ of $\pm v/2$ in the first factor. Since $r-s$ is even, the two signs
give the same contribution, and the coefficient of $u^{N-r}v^r$ in the sum of the
first two terms of \eqref{transformed} equals
\[
 2^{1-r}\sum_{\substack{s\le r\\s\text{ odd}}}\binom{N-s}{r-s}c_s.
\]

Now, we multiply the row with index $r$ by $2^{r-1}$ and we denote by $S$ the
resulting matrix, which has integer entries. We claim that $S$ is invertible
modulo $2$. A vector in the kernel of $S$ over $\mathbb F_2$ satisfies
\begin{equation}\label{mod2}
 \sum_{\substack{s\le r\\s\text{ odd}}}\binom{N-s}{r-s}c_s
 =2^{r-1}(c_r-c_{N-r})\qquad\text{in }\mathbb F_2
\end{equation}
for every odd $r$ with $1\le r\le N-1$. The equation with $r=1$ reads
$c_1=c_1-c_{N-1}$, so that $c_{N-1}=0$. Next, we add all the equations. Before
reduction modulo $2$, the coefficient of $c_s$ on the left-hand side is
\[
 \sum_{\substack{0\le k\le N-s\\k\text{ even}}}\binom{N-s}{k}=2^{N-s-1},
\]
which is odd only for $s=N-1$. On the right-hand side only the equation with
$r=1$ contributes. Hence $c_{N-1}=c_1-c_{N-1}$, and therefore $c_1=0$. For
$r\ge3$ the right-hand side of \eqref{mod2} vanishes, and the remaining equations
form a triangular system in which $c_r$ has coefficient one. It follows
successively that $c_3=c_5=\cdots=c_{N-1}=0$, which proves our claim. When $m=1$,
the first equation is already sufficient.

Thus $\det S$ is odd. Since the product of the row multipliers is
$2^{0+2+\cdots+(2m-2)}=2^{m(m-1)}$, we obtain $\det S=2^{m(m-1)}\det\Lop$, and
\eqref{val} follows.
\end{proof}

We now have all the ingredients to prove the converse.

\begin{proof}[Proof of Theorem \ref{thconv}]
On the quotient of $\AN$ by $\langle x^N-y^N\rangle_{\Q}$ we consider the basis
\[
 e_j=x^{j-1}y^{w-j-1}-x^{w-j-1}y^{j-1},\qquad j\in J,
\]
where the even indices $j$ are listed first. In order to find the matrix of the
induced operator, let
\[
 f(x,y)=\sum_{j=2}^{w-2}b_j\,x^{j-1}y^{w-j-1},\qquad b_{w-j}=-b_j,
\]
where the $b_j$ with $j\in J$ are arbitrary rational numbers. For $p+q=w$ and
$p,q\ge2$, the coefficient of $x^{p-1}y^{q-1}$ in $f(x,z)-f(y,z)$ is
\[
 \sum_{j=2}^{w-2}2^{j+1-w}
 \left(\binom{w-j-1}{p-j}-\binom{w-j-1}{q-j}\right)b_j
 =2\sum_{j=2}^{w-2}K_{pj}b_j,
\]
by the symmetry of the binomial coefficients. For $p\in J$, the right-hand side
is equal to $2\sum_{j\in J}R_{pj}b_j$. On the other hand, the last two terms in
\eqref{op} contribute $-2b_p$ if $p$ is even and $0$ if $p$ is odd. Only the pure
powers of $x$ and $y$ are discarded in the quotient. Therefore, the matrix of the
induced operator is
\begin{equation}\label{bigmatrix}
 2\begin{pmatrix}
   R_{EE}-I & R_{EO}\\
   R_{OE}   & R_{OO}
  \end{pmatrix}.
\end{equation}

Since $\Lop$ fixes $x^N-y^N$, its determinant is equal to the determinant of
\eqref{bigmatrix}, which is a matrix of order $m-1$. By taking the Schur
complement of the first block and using \eqref{schur}, we obtain
\begin{equation}\label{fact}
 \det\Lop=(-1)^{|E|}\,2^{m-1}\det(I-R_{EE})\det H_w.
\end{equation}
By Lemma \ref{det}, the left-hand side is different from zero, and hence $H_w$ is
invertible. In addition, \eqref{val} gives
\[
 \nu_2\bigl(\det(I-R_{EE})\det H_w\bigr)=1-m^2.
\]

Finally, since $H_w$ is invertible, the relation \eqref{mainmatrix} allows us to
recover $v_O$ from $d_O$, and then the first equation in \eqref{blocks} gives
$v_E$. Together with the inclusion $\Pw\subseteq\Tw$ and Corollary
\ref{charlton}, this proves \eqref{mainspan} and completes the proof of the
theorem.
\end{proof}

\subsection{Two examples: weights eight and twelve}\label{examples}

\textbf{Weight eight}
In this case $J=\{2,3\}$. Let us write $P=t(3)t(5)$ and $T=t(8)$. We have
$t(2)t(6)=\frac{21}{17}T$ and $t(4)^2=\frac{35}{34}T$. Using \eqref{stuffle} to
eliminate $t(6,2)$, $t(5,3)$ and $t(4,4)$, the identity \eqref{mid} for $p=2$ and
$p=3$ becomes
\begin{align*}
 t(2,6)&=\frac{3}{16}\,t(2,6)+\frac18\,t(3,5)-\frac14\,P+\frac{487}{1088}\,T,\\
 \D35&=-\frac{5}{64}\,t(2,6)-\frac1{32}\,t(3,5)-\frac18\,P+\frac{263}{2176}\,T.
\end{align*}
Modulo products this reads $v_2=\frac{2}{13}v_3$ and $d_3=-\frac{9}{208}v_3$,
so that $H_8=(-9/208)$. If we solve the system before passing to classes, we
obtain the exact inverse formulas
\begin{equation}\label{weight8}
\begin{aligned}
 t(2,6)&=-\frac{32}{9}\,\D35-\frac23\,t(3)t(5)+\frac{1013}{1224}\,t(8),\\
 t(3,5)&=-\frac{208}{9}\,\D35-\frac73\,t(3)t(5)+\frac{259}{144}\,t(8).
\end{aligned}
\end{equation}

For comparison, Xu and Zhao \cite[(1.1)]{XZ} evaluated the double value with the
opposite order of the arguments. In our notation, their formula reads
\[
 4\D53=-\frac{3807}{16384}\,\zeta(8)+\frac{219}{1024}\,\zeta(3)\zeta(5)
 -\frac{153}{2048}\,\zeta(2,6).
\]
Combined with $\D35+\D53=-\frac{19}{544}\,t(8)$, which is a particular case of
\eqref{beta}, this also allows us to express \eqref{weight8} in terms of
classical multiple zeta values.

\textbf{Weight twelve}
Here we have $E=\{2,4\}$ and $O=\{3,5\}$. From \eqref{blocks} and \eqref{schur}
we find
\[
 \begin{pmatrix}v_2\\v_4\end{pmatrix}
 =\frac1{479}\begin{pmatrix}138&46\\-48&-16\end{pmatrix}
 \begin{pmatrix}v_3\\v_5\end{pmatrix}
\]
and
\[
 \begin{pmatrix}d_3\\d_5\end{pmatrix}
 =\frac1{245248}\begin{pmatrix}13268&15759\\-20328&-19230\end{pmatrix}
 \begin{pmatrix}v_3\\v_5\end{pmatrix}.
\]
The first matrix has rank one, and this gives the relation $8v_2+23v_4=0$. On the
other hand, the second matrix is $H_{12}$, and its determinant is equal to
$2127/1961984$. In other words, the two barred values recover both odd components
$v_3$ and $v_5$, whereas in this computation the two even components provide only
one linear combination of them.

\section{An application to odd divisors}\label{putnam}

Let $A(k)$ be the number of odd divisors of $k$ in the interval $[1,\sqrt{2k})$.
In this section we study the series
\[
 F(n)=\sum_{k=1}^{\infty}(-1)^{k-1}\frac{A(k)}{k^n},\qquad n\ge1.
\]
The evaluation of $F(1)$ is Problem B6 of the 2015 William Lowell Putnam
Competition \cite{Putnam}. As we shall see, for higher exponents the same
restriction on the divisors leads to doubly barred double $t$-values of both
parities.

Let us write $k=dm$ with $d=2\ell-1$. The inequality $d^2<2dm$ is equivalent to
$\ell\le m$, and $k\equiv m\pmod2$. Hence, for $n\ge2$, by absolute convergence we
have
\begin{equation}\label{harm}
 F(n)=\sum_{m=1}^{\infty}\frac{(-1)^{m-1}}{m^n}
 \sum_{\ell=1}^{m}\frac{1}{(2\ell-1)^n}.
\end{equation}
In the notation of Xu and Wang \cite{XW}, this is
$2^{-n}\widetilde S_{n,\bar n}$.

\subsection{The case \texorpdfstring{$n=1$}{n=1}}
For the sake of completeness, let us first recover the value of $F(1)$. We take
the cutoff $k\le R$ before the summation over $\ell$. The alternating sum over
$\ell\le m\le R/(2\ell-1)$ has absolute value at most $1/\ell$, and the series
$\sum_{\ell\ge1}1/(\ell(2\ell-1))$ converges. Therefore, we may let $R\to\infty$
term by term. If we write each tail as the integral of a geometric series, we
obtain
\begin{align*}
 F(1)&=\sum_{\ell=1}^{\infty}\frac{1}{2\ell-1}
        \sum_{m=\ell}^{\infty}\frac{(-1)^{m-1}}{m}
      =\sum_{\ell=1}^{\infty}\frac{2(-1)^{\ell-1}}{2\ell-1}
        \int_0^1\frac{x^{2\ell-1}}{1+x^2}\,dx\\
     &=2\int_0^1\frac{\arctan x}{1+x^2}\,dx=\frac{\pi^2}{16},
\end{align*}
where the interchange of the sum and the integral is justified by the same
majorant.

\subsection{Higher exponents}
For $n\ge2$ and $1\le j\le n$ we put $C_{n,j}=\binom{2n-j-1}{n-1}$. Also, let
\[
 \eta(j)=\sum_{m=1}^{\infty}\frac{(-1)^{m-1}}{m^j},
\]
so that $\eta(1)=\log2$ and $\eta(j)=(1-2^{1-j})\zeta(j)$ for $j>1$.

\begin{proposition}\label{Fformula}
For every integer $n\ge2$, we have
\begin{equation}\label{F}
\begin{aligned}
 \frac{F(n)}{(-2)^n}
  ={}&\frac{\beta(n)^2-t(2n)}{2}\\
 &+\sum_{j=1}^{n-1}C_{n,j}
   \left(\beta(j)\beta(2n-j)-t(2n)-\D{2n-j}j
   +\frac{(-1)^{j+1}}{2^j}\,\eta(j)\,t(2n-j)\right).
\end{aligned}
\end{equation}
Moreover, after applying \eqref{mid}, the only doubly barred values left in this
expression are $\D{2n-2r}{2r}$ with $1\le r\le\lfloor(n-1)/2\rfloor$.
\end{proposition}

\begin{proof}
We begin by writing the inner sum in \eqref{harm} as the difference between the
full series and its tail, namely
\[
 \sum_{\ell=1}^{m}\frac{1}{(2\ell-1)^n}
 =\sum_{b\in\Odd}\left(\frac{1}{b^n}-\frac{1}{(2m+b)^n}\right).
\]
On the other hand, by partial fractions we have
\[
 \frac{1}{x^n(x+b)^n}=\sum_{j=1}^{n}\frac{C_{n,j}}{b^{2n-j}}
 \left(\frac{(-1)^{n-j}}{x^j}+\frac{(-1)^n}{(x+b)^j}\right).
\]
Let us put $x=2m$. The term with $j=n$ at the pole $x=0$ is equal to
$x^{-n}b^{-n}$, and it cancels the contribution of $b^{-n}$. In the terms which
contain $a=2m+b$, the sign is taken into account by the identity
$\chi(a)\chi(b)=(-1)^m$. Therefore, we obtain
\begin{equation}\label{intermediate}
 \frac{F(n)}{(-2)^n}=\sum_{j=1}^{n}C_{n,j}\,\D j{2n-j}
 +\sum_{j=1}^{n-1}\frac{(-1)^{j+1}C_{n,j}}{2^j}\,\eta(j)\,t(2n-j).
\end{equation}

The terms with $j\ge2$ are absolutely convergent, so only the case $j=1$ needs an
explanation. Here we first sum over $m\le M$ for each fixed $b$. The alternating
sums with denominators $2m$ and $2m+b$ are bounded uniformly in $b$ and $M$, and
the series $\sum_{b}b^{1-2n}$ converges. The same bound holds if we use the
cutoff $2m+b\le R$ instead, and this gives the limit which defines $\D1{2n-1}$.

Finally, we apply \eqref{beta} to every term of the first sum in
\eqref{intermediate}. For $j=n$ we use $C_{n,n}=1$ and
$2\D nn=\beta(n)^2-t(2n)$. This proves \eqref{F}. The last assertion follows from
Theorem \ref{thmid}, since for odd $j$ the value $\D{2n-j}j$ is expressed by
\eqref{mid} in terms of ordinary $t$-values.
\end{proof}

\subsection{The values \texorpdfstring{$F(2)$ and $F(3)$}{F(2) and F(3)}}
Let us write $L=\log2$ and let $G=\beta(2)$ be Catalan's constant. For $n=2$,
formula \eqref{F} gives
\[
 F(2)=2G^2-\frac{\pi^4}{24}+4L\,t(3)-8\D31.
\]
By \eqref{unit} and $t(2,2)=\frac14t(4)$, we have
$\D31=\frac12t(3,1)-\frac1{16}t(4)$, and hence
\[
 F(2)=2G^2-4\bigl(t(3,1)-L\,t(3)\bigr)-\frac72\,t(4).
\]
We also mention that the known evaluation of $4F(2)=\widetilde S_{2,\bar2}$, see
\cite[Example~3.12 in the preprint]{XW}, reads
\begin{equation}\label{Ftwo}
 F(2)=4\Li_4\left(\frac12\right)+2G^2+\frac72\,L\,\zeta(3)
 +\frac{L^4-\pi^2L^2}{6}-\frac{151\pi^4}{2880},
\end{equation}
where $\Li_s(x)=\sum_{k\ge1}x^k/k^s$ for $|x|<1$ is the polylogarithm.

For $n=3$ we have $C_{3,1}=6$ and $C_{3,2}=3$, and \eqref{F} gives
\[
 F(3)=\frac{53\pi^6}{1280}-24G\beta(4)-24L\,t(5)+48\D51+24\D42.
\]
The value $\D51$ can be simplified further. Indeed, \eqref{unit} yields
\[
 \D51=\frac12\,t(5,1)+\frac14\,t(4,2)+\frac18\,t(3,3)+\frac1{16}\,t(2,4)
 -\frac1{32}\,t(6),
\]
while the identity \eqref{mid} with $(p,q)=(4,2)$ becomes
\[
 t(4,2)=-\frac18\,t(6)+\frac3{16}\,t(2,4)+\frac14\,t(3,3)+\frac5{16}\,t(4,2)
 +\frac1{16}\,t(2)t(4).
\]
Now, using the fact that $t(2,4)+t(4,2)=\frac14t(6)$ and $2t(3,3)=t(3)^2-t(6)$,
we deduce that
\[
 7\,t(4,2)=t(3)^2-t(6)
 \qquad\text{and}\qquad
 \D51=\frac12\,t(5,1)+\frac5{56}\,t(3)^2-\frac{47}{448}\,t(6).
\]
Finally, we substitute $t(6)=\pi^6/960$ and we use \eqref{beta} to reverse the
arguments of $\D42$. We obtain
\begin{equation}\label{Fthree}
 F(3)=24\bigl(t(5,1)-\D24-L\,t(5)\bigr)+\frac{105}{32}\,\zeta(3)^2
 +\frac{5\pi^6}{448}.
\end{equation}

\section{Comments and remarks}\label{comments}

\subsection{Classical double zeta values}
For even $w\ge6$, let
\[
 \mathcal Z_w^{(2)}=\spn\{\zeta(r,w-r):2\le r\le w-1\}.
\]
Jin and Li \cite[Proposition~4.12]{JL}, who use the reversed order of the indices,
proved the inclusion $\mathcal Z_w^{(2)}\subseteq\Tw$. By combining it with
Theorem \ref{thconv}, we obtain the following consequence.

\begin{corollary}\label{classical}
For every even integer $w\ge6$, we have
\[
 \mathcal Z_w^{(2)}\subseteq\Pw+\spn\{\D p{w-p}:p\in I_w\}.
\]
\end{corollary}

In particular, a formula which expresses all these barred values in terms of
products of single zeta values, as considered in \cite[Remark~4.4]{XZ}, would
provide such formulas for all classical double zeta values of the same weight.

\subsection{On the depth}
We would like to point out that the bound on the depth in Corollary
\ref{charlton} concerns ordinary $t$-values and alternating Euler sums. If one
converts the ordinary $t$-values into classical multiple zeta values, for
instance by \cite[Theorem~1.4]{CHS}, this bound need not be preserved.

\subsection{On the series \texorpdfstring{$F(n)$}{F(n)}}
The number of doubly barred values in Proposition \ref{Fformula} only counts the
terms which occur in our formula, and we do not claim that it is minimal. One may
also rewrite the values $\eta(j)$ in \eqref{F} in terms of $t$-values, since
$\eta(j)=\frac{2^j-2}{2^j-1}\,t(j)$ for $j>1$, while for $j=1$ one can use the
relation
\[
 t(2)\log2=t(2,1)+\frac12\,t(3)
\]
from \cite[Appendix~A]{H}.

Let us also comment on the different forms of \eqref{Ftwo} and \eqref{Fthree}.
The barred value $\D24$ which remains in \eqref{Fthree} has two even arguments. In
this parity, the permutation from Section \ref{secforward} acts on the ordinary
value $t(p,q)$ and not on $\D pq$, so Theorem \ref{thmid} does not eliminate it.


\begin{thebibliography}{99}

\bibitem{BBV}
J. Bl\"umlein, D. J. Broadhurst, J. A. M. Vermaseren,
\href{https://arxiv.org/abs/0907.2557}{\emph{The multiple zeta value data mine}},
Comput. Phys. Commun. \textbf{181} (2010), 582--625.

\bibitem{Br}
F. Brown,
\emph{Mixed Tate motives over $\mathbb Z$},
Ann. of Math. \textbf{175} (2012), 949--976.

\bibitem{Ch}
S. Charlton,
\href{https://doi.org/10.1016/j.indag.2024.12.001}{\emph{On the evaluations of
multiple $S$- and $T$-values of the form
$S(\overset{(-)}{2},1,\ldots,1,\overset{(-)}{1})$ and
$T(\overset{(-)}{2},1,\ldots,1,\overset{(-)}{1})$}},
Indag. Math. \textbf{36} (2025), 1055--1083.

\bibitem{CHS}
S. Charlton, M. E. Hoffman, N. Sato,
\emph{An explicit Galois descent for multiple $t$-values of maximal height},
preprint, \href{https://arxiv.org/abs/2605.10262}{arXiv:2605.10262} (2026).

\bibitem{H1}
M. E. Hoffman,
\emph{Multiple harmonic series},
Pacific J. Math. \textbf{152} (1992), 275--290.

\bibitem{H}
M. E. Hoffman,
\href{https://arxiv.org/abs/1612.05232}{\emph{An odd variant of multiple zeta
values}},
Commun. Number Theory Phys. \textbf{13} (2019), 529--567.

\bibitem{JL}
Z. Jin, J. Li,
\href{https://doi.org/10.2140/ant.2020.14.2685}{\emph{Motivic multiple zeta
values relative to $\mu_2$}},
Algebra Number Theory \textbf{14} (2020), 2685--2712.

\bibitem{KT}
M. Kaneko, K. Tasaka,
\href{https://doi.org/10.1007/s00208-013-0930-5}{\emph{Double zeta values, double
Eisenstein series, and modular forms of level $2$}},
Math. Ann. \textbf{357} (2013), 1091--1118.

\bibitem{LLO}
L. Lai, C. Lupu, D. Orr,
\emph{Elementary proofs of Zagier's formula for multiple zeta values and its odd
variant},
Proc. Amer. Math. Soc. \textbf{154} (2026), 11--24.

\bibitem{Lu}
C. Lupu,
\emph{Another look at Zagier's formula for multiple zeta values involving Hoffman
elements},
Math. Z. \textbf{301} (2022), 3127--3140.

\bibitem{M}
T. Murakami,
\href{https://doi.org/10.1007/s00208-021-02209-3}{\emph{On Hoffman's $t$-values of
maximal height and generators of multiple zeta values}},
Math. Ann. \textbf{382} (2022), 421--458.

\bibitem{Putnam}
\href{https://www.kskedlaya.org/putnam-archive/2015s.pdf}{\emph{Solutions to the
2015 William Lowell Putnam Mathematical Competition}},
Problem B6, Putnam Archive.

\bibitem{XW}
C. Xu, W. Wang,
\href{https://doi.org/10.5802/crmath.453}{\emph{Dirichlet type extensions of Euler
sums}},
C. R. Math. Acad. Sci. Paris \textbf{361} (2023), 979--1010.
Preprint \href{https://arxiv.org/abs/2009.11704}{arXiv:2009.11704}.

\bibitem{XZ}
C. Xu, J. Zhao,
\emph{Motivic alternating multiple mixed values via Galois descent: unramified
families and a classification conjecture},
preprint, \href{https://arxiv.org/abs/2609.09917v2}{arXiv:2609.09917v2} (2026).

\bibitem{Zag1}
D. Zagier,
\emph{Values of zeta functions and their applications},
in: First European Congress of Mathematics, Vol. II (Paris, 1992), 497--512,
Progr. Math., vol.~120, Birkh\"auser, Basel, 1994.

\bibitem{Zag2}
D. Zagier,
\emph{Evaluation of the multiple zeta values $\zeta(2,\ldots,2,3,2,\ldots,2)$},
Ann. of Math. \textbf{175} (2012), 977--1000.

\bibitem{Z}
J. Zhao,
\href{https://doi.org/10.1142/9634}{\emph{Multiple Zeta Functions, Multiple
Polylogarithms and Their Special Values}},
Ser. Number Theory Appl., vol.~12, World Scientific, 2016.

\end{thebibliography}
\end{document}